\documentclass[11pt]{amsart}
\usepackage{amsfonts,latexsym,amsthm,amssymb,graphicx}
\usepackage[all]{xy}
\usepackage{hyperref}
\usepackage[usenames]{color} 

\DeclareFontFamily{OT1}{rsfs}{}
\DeclareFontShape{OT1}{rsfs}{n}{it}{<-> rsfs10}{}
\DeclareMathAlphabet{\mathscr}{OT1}{rsfs}{n}{it}

\CompileMatrices

\newtheorem{theorem}{Theorem}[section]
\newtheorem{lemma}[theorem]{Lemma}
\newtheorem{corol}[theorem]{Corollary}
\newtheorem{prop}[theorem]{Proposition}

{\theoremstyle{definition} }
{\theoremstyle{remark} \newtheorem{remark}[theorem]{Remark}
\newtheorem{example}[theorem]{Example}}

\numberwithin{equation}{section}

\newcommand{\Abb}{{\mathbb{A}}}
\newcommand{\Cbb}{{\mathbb{C}}}
\newcommand{\uCbb}{\underline{\Cbb}^\bullet}
\newcommand{\Kbb}{{\mathbb{K}}}
\newcommand{\Pbb}{{\mathbb{P}}}
\newcommand{\Tbb}{{\mathbb{T}}}
\newcommand{\Wbb}{{\mathbb{W}}}
\newcommand{\Zbb}{{\mathbb{Z}}}
\newcommand{\cA}{{\mathscr A}}
\newcommand{\cE}{{\mathscr E}}
\newcommand{\cI}{{\mathscr I}}
\newcommand{\cL}{{\mathscr L}}
\newcommand{\cO}{{\mathscr O}}
\newcommand{\cP}{{\mathscr P}}
\newcommand{\cV}{{\mathscr V}}
\newcommand{\cY}{{\mathscr Y}}
\newcommand{\cX}{{\mathscr X}}
\newcommand{\one}{1\hskip-3.5pt1}
\newcommand{\cma}{{c_{\textrm{Ma}}}}
\newcommand{\csm}{{c_{\textrm{SM}}}}
\newcommand{\saf}{\,}
\newcommand{\vancy}{\Kbb^\bullet}
\newcommand{\qede}{\hfill$\lrcorner$}
\newcommand{\ctop}{{c_{\textrm{top}}}}

\DeclareMathOperator{\rk}{rk}
\DeclareMathOperator{\id}{id}
\DeclareMathOperator{\Spec}{Spec}
\DeclareMathOperator{\Eu}{Eu}
\DeclareMathOperator{\Sym}{Sym}
\DeclareMathOperator{\CC}{CC}

\title{
The characteristic cycle of an embedded scheme
}
\author{Paolo Aluffi}
\address{
Mathematics Department, 
Florida State University,
Tallahassee, FL, 32306, U.S.A.
}
\email{paluffi@fsu.edu}

\begin{document}

\begin{abstract}
We realize the characteristic cycle of a proper closed subscheme of a nonsingular complex algebraic
variety as the push-forward of the characteristic cycle associated with a complex of sheaves
of vanishing cycles determined by a corresponding `Cayley hypersurface'. This result provides
a more conceptual explanation and a sharpening of a known formula for the 
Chern-Schwartz-MacPherson class of an embedded scheme.
\end{abstract}

\maketitle

%%%

\section{Introduction}\label{intro}

\subsection{The results}
We work over $\Cbb$. 
In~\cite{MR4010562}, a formula for the Chern-Schwartz-{MacPher\-son} class of a closed 
subscheme $X$ of a nonsingular variety $V$ is obtained in terms of the Segre class of an 
associated scheme $\cY$ in a projective bundle over $V$. This formula generalizes an older 
result concerning {\em hypersurfaces,\/} for which the associated scheme is the singularity 
(or `Jacobian') 
subscheme of the hypersurface. Formulas of this type are desirable since they
provide a link between the theory of characteristic classes for singular
varieties and one of the most basic ingredients of Fulton-MacPherson intersection theory.
For instance, well-established algorithms are known for computing Segre classes in suitable
ambient spaces (e.g., projective space, or more general toric varieties), and these algorithms
can then yield methods for the effective computation of Chern-Schwartz-MacPherson classes. 
In fact, most
implemented algorithms for the computation of Chern-Schwartz-MacPherson classes employ 
the aforementioned result for hypersurfaces and the application of an expensive `inclusion-exclusion' 
principle (\cite{MR1956868}, \cite{MR3484270}, \cite{MR3608162}, \cite{MR4011552} among 
others). The main result of~\cite{MR4010562} bypasses inclusion-exclusion, by relating the 
Chern-Schwartz-MacPherson class directly to the Segre class of a single subscheme of a 
bundle over the given nonsingular ambient space. 

The result of~\cite{MR4010562} is less than optimal because it is stated as an equality
{\em after
push-forward to the ambient variety $V$.\/} If $V$ is, for example, projective space, then
this is a substantial loss of information. On the other hand, the Chern-Schwartz-MacPherson
class of $X$ is the avatar in the Chow group $A_*X$ of the {\em characteristic cycle\/} of $X$,
the microlocal object associated with the constant sheaf $\uCbb_X$.
There is a somewhat counterintuitive aspect here, in that the constant sheaf is of course the
`simplest' sheaf one can associate with $X$, while the characteristic cycle is on the contrary
a very subtle invariant, generally hard to compute. As stated in~\cite[\S1.6]{MR4010562}, 
it is a natural project to provide a `characteristic cycle version' of the main result 
of~\cite{MR4010562}, and the hope would be that this would strengthen the result by
placing it, as is natural, in the appropriate Chow group $A_*X$. 

This program is carried out in this note. Every closed subscheme $X$ of a nonsingular variety 
$V$ may be realized as the zero-scheme of a section $s$ of a vector bundle $E$ over~$V$, 
and this choice naturally determines a globally defined function $\sigma$ on the total space of 
the dual $E^\vee$: for short, $\sigma(v)= v(s)$. The vanishing of this
function is a hypersurface on~$E^\vee$. Close relatives of this construction are attributed to 
Arthur Cayley in the literature (see~\cite[Chapter 3, \S3]{MR1264417}),and their relevance to the study of characteristic classes was already recognized in work of
Callejas-Bedregal et al.; indeed, it is named {\em Cayley-Bedregal reduction\/} in the 
recent~\cite{CCMS}.

Our main object of study will be the complex of sheaves of vanishing cycles 
$\phi_{\sigma}[-1]\uCbb_{E^\vee}$, and in fact more properly its extension by~$0$
\[
\vancy_{V,E,s}:=j_! \phi_{\sigma}[-1]\uCbb_{E^\vee}
\]
on the projective completion $\cV':=\Pbb(E^\vee\oplus \one)$ of $E^\vee$; $j: E^\vee 
\hookrightarrow \cV'$ denotes the open embedding. This complex of sheaves is supported 
on $\cV'_X:=\Pbb(E^\vee\oplus \one)|_X$, which maps properly to~$X$. 
Let $\CC(\vancy_{V,E,s})$ denote its characteristic cycle.
We will prove:

\begin{theorem}\label{thm:mainCC}
The Lagrangian push-forward of $\CC(\vancy_{V,E,s})$ in the cotangent
bundle to $V$ equals the characteristic cycle of $X$.
\end{theorem}

This accomplishes the desiderata mentioned earlier in this introduction.
It follows immediately once we prove that the proper direct image of 
$\vancy_{V,E,s}$ in the derived category over~$X$
is, up to an even shift, the constant sheaf $\uCbb_X$.

The strength of Theorem~\ref{thm:mainCC} is that the characteristic cycle $\CC(\vancy_{V,E,s})$ 
is effectively realizable in terms of the exceptional divisor of a Jacobian blow-up. 
This leads to the following precise result.

\begin{theorem}\label{thm:mainII}
The Chern class of $\CC(\vancy_{V,E,s})$ in the Chow group of 
$\cV'_X=\Pbb(E^\vee\oplus \one)|_X$ equals
\[
c({\rho'}^*TV|_X)\cap \left(c({\rho'}^*E^\vee|_X\otimes\cO(1))\cap
(s(\cY',\cV')^\vee \otimes_{\cV'} \cO(1))\right)\saf.
\]
\end{theorem}

In this statement, $\rho': \cV'_X \to X$ is the projection and $\cY'$ is a subscheme of $\cV'$ 
determined by the presentation of $X$. Essentially, it is the singularity
subscheme of the Cayley hypersurface; it records linear relations among differentials of the 
components of the section defining $X$. The statement also uses the notation ${}^\vee$,
$\otimes$ introduced in~\cite{MR96d:14004}. All these items were discussed  
in~\cite{MR4010562}; we will recall the precise definitions below, in~\S\ref{sec:Chern}.

\begin{corol}\label{cor:CSMcons}
With notation as above, the Chern-Schwartz-MacPherson class of $X$ equals
\[
\csm(X) = c(TV|_X) \cap \rho'_*\left(c({\rho'}^*E^\vee|_X\otimes\cO(1))\cap
(s(\cY',\cV')^\vee \otimes_{\cV'} \cO(1))\right)
\]
in $A_*X$.
\end{corol}

This is an improvement on the corresponding result in~\cite{MR4010562}, specifically,
\cite[Corollary~2.6]{MR4010562}, in three respects. First, it is an equality {\em in the Chow 
group of $X$,\/} not after push-forward to the ambient nonsingular variety $V$. Second, 
no rank restrictions are imposed on~$E$ (in~\cite[Corollary~2.6]{MR4010562}, it is assumed
that the rank of $E$ exceeds the dimension of~$V$). Third, it is actually somewhat simpler
than the formula presented in {\it loc.cit.}

This last point raises a technical issue. Does Corollary~\ref{cor:CSMcons}
completely recover the result for arbitrary $X$ in~\cite{MR4010562}, given that the formulas 
are subtly different? We prove that, under the rank restriction mentioned above, the 
formulas determine equal classes as needed. In fact, we identify their difference precisely
regardless of the rank: up to a natural factor, this difference is Fulton's `localized
top Chern class' of~\cite[\S14.1]{85k:14004}. 

We also note that Corollary~\ref{cor:CSMcons} can naturally be viewed as an explicit formula 
for the {\em Segre-Schwartz-MacPherson\/} class, i.e., $c(TV|_X)^{-1}\cap \csm(X)$.
There are direct applications of Segre-Schwartz-MacPherson classes to e.g., 
Thom polynomials and to Schubert calculus, see \cite{MR3585782}, \cite{MR4381917},
\cite{MR4925160}, \cite{MR4969301} among many others. Most of these applications deal
with the {\em equivariant\/} theory of Chern- and Segre-Schwartz-MacPherson classes.
It would be a natural project to extend the results of this note to the equivariant setting.

\subsection{Discussion}
The use of complexes of vanishing (or nearby) cycles in the context of characteristic classes 
for singular varieties was initiated, as far as we know, by Verdier, \cite{MR629126}. 
A treatment close to the direction taken in this note was given by Parusi\'nski and Pragacz
in~\cite{MR2002g:14005}, dealing with the case of hypersurfaces and providing an
alternative proof of the Segre class formula for the Chern-Schwartz-MacPherson class
presented in~\cite{MR2001i:14009}. This reference was important to us; the present note
may be viewed as a generalization to arbitrary closed subschemes of the result for
hypersurfaces proved in~\cite{MR2002g:14005}. A vanishing cycle approach is also at the 
root of~\cite{MR3232012}, which deals more directly with the so-called {\em Milnor class\/}
of a hypersurface. Surveys by Sch\"urmann (\cite{MR3074936}) and Maxim (\cite{MR4190086})
may be recommended for further background and history.

Milnor classes of {\em complete intersections,\/} again through the machinery of vanishing
cycles, are treated in~\cite{MR3053711} and in the recent~\cite{CCMS}, to which we also
refer the reader for a more thorough historical account. `Cayley hypersurfaces' figure 
prominently in this work. (We note that \cite[Theorem~2.3]{CCMS} deals with more general 
subschemes.)

We do not deal specifically with hypersurfaces or complete intersections in this note, partly 
because the topic 
has been studied extensively in these previous references. 
A common feature of the vanishing-cycle constructions in these references, starting 
from~\cite{MR2002g:14005}, is the blanket assumption that the relevant bundles satisfy some
hypothesis guaranteeing the existence of sufficiently general sections. For instance, 
\cite[\S5]{MR2002g:14005}: {\em ``\dots we suppose that there exists a section $g\in H^0(X,L)$
such that $Z' = g^{-1}(0)$ is smooth and transverse to the strata of a (fixed) Whitney 
stratification\dots''\/}; \cite[p.~221]{MR3053711}; \cite{MR3232012}, opening paragraph; 
\cite[\S4.4]{CCMS}.
The results of this paper do {\em not\/} assume any positivity hypotheses or the existence 
of any general section with prescribed properties. 
The reason this is possible is the very fact that {\em we do not make any regularity assumption
on the section $s$ of the given bundle.\/} In other words, we do not limit ourselves to local
complete
intersections. This allows us to replace a given section $s$ of the bundle $E$ with the (obviously
non-regular) section $(s,0)$ of the `stabilization' $E\oplus \one$. It is this added flexibility that
provides us with the natural choice of the complex of sheaves of vanishing cycles given above. 
The choice is truly natural, in the sense that it is trivially preserved by automorphisms
of the presentation $(V,E,s)$. (It is easy to see that {\em no\/} `natural' choice of an appropriate 
complex exists on the unstabilized projective bundle.)

The paper is organized as follows. In~\S\ref{sec:vancycbun} we recall preliminaries and 
introduce the complex~$\vancy_{V,E,s}$. Theorems~\ref{thm:mainII} and~\ref{thm:mainCC}
are proved in~\S\ref{sec:Chern} and~\S\ref{sec:mainpf}, respectively. In~\S\ref{sec:CSM}
we discuss the application to the computation of the Chern-Schwartz-MacPherson class
of an embedded scheme, detailing the relation of the material in this note with the main result 
of~\cite{MR4010562}.
\medskip

{\em Acknowledgments.} The author was supported in part by an award from the Simons
Foundation, SFI-MPS-TSM-00013681; he also thanks Caltech for hospitality.
He is grateful to David Massey for discussions that led to the writing of this paper. 

The author acknowledges extensive use of ChatGPT~6.2 in the construction of several 
arguments and for proofreading purposes. Of course the author retains full responsibility 
for the content of this paper.

%%%

\section{The complex of sheaves of vanishing cycles determined by a section of a 
vector bundle}\label{sec:vancycbun}

We work over $\Cbb$.
The following situation was considered in~\cite{MR4010562}, and we adopt notation as in
{\em loc.cit.\/} and refer the reader to the same reference for more details.
We denote by $V$ a fixed nonsingular variety and let $X\subsetneq V$ be a closed subscheme;
$\iota: X \hookrightarrow V$ will be the inclusion map. Our most direct aim is to produce a
concrete realization of the characteristic cycle of $X$ in $V$; this is a conical Lagrangian 
cycle in the cotangent bundle $T^*V$.

We may and will assume that $X$ is the zero-scheme of a nonzero section $s$ of a vector 
bundle $E$ over~$V$
(cf.~\cite[B.8]{85k:14004}). Explicitly, we can choose $E=\Spec(\Sym \cE)$, where $\cE$ is
any locally free sheaf surjecting onto the ideal sheaf $\cI_{X,V}$ of $X$ in $V$.
The section $s$ is dual to the composition
\begin{equation}\label{eq:sig}
\quad\cE \twoheadrightarrow \cI_{X,V} \hookrightarrow \cO_V\saf.
\end{equation}
After restriction to $X$, $\cE|_X$ maps to $\cI_{X,V}/\cI_{X,V}^2$, and hence to the restriction
$\Omega^1_V|_X$ of the sheaf of differential forms on $V$ to $X$. Equivalently, we have a 
distinguished morphism of~$E^\vee|_X$ to the cotangent bundle restricted to $X$:
\begin{equation}\label{eq:diff}
E^\vee|_X \to T^\vee V|_X\saf.
\end{equation}

We will work with the projective bundles (of lines) associated with 
the dual of $E$, $\cV:=\Pbb(E^\vee)$, and with its extension by a trivial factor $\one:=\cO_V$:
$\cV':=\Pbb(E^\vee\oplus \one)$. 
The bundle~$\cV'$ is the `projective completion' of $E^\vee$; we let $j: E^\vee \to \cV'$ denote
the inclusion. The complement of $E^\vee$
in $\cV'$ is the copy $\Pbb(E^\vee\oplus 0)$ of $\cV$. Thus, we view $\cV$ as the Cartier 
divisor in $\cV'$ determined by the section $z$ of $\cO(1)$ corresponding to the coordinate
of the trivial factor in $E^\vee\oplus \one$. 
We will also consider the restrictions to $X$:
\[
\rho:\cV_X \to X\quad, \quad \rho':\cV'_X \to X\saf.
\]
Every subscheme $Z$ of $\cV$ determines a cone in $E^\vee$, whose closure in $\cV'$ we
will denote by~$Z'$. Then $Z=Z'\cap \cV$, and this intersection is `splayed': 
the generators of the ideal of~$Z$ only involve coordinates of $E^\vee$, not $z$.

The section $s: \cO_V\to E$ tautologically determines a globally defined function $\sigma$
on the total space of $E^\vee$ (in fact, this is nothing but~\eqref{eq:sig}) and therefore a
shifted complex of sheaves of vanishing cycles with $\Cbb$-coefficients,
\[
\phi_{\sigma}[-1]\uCbb_{E^\vee}\saf.
\]
The main object of study in this note is the extension by $0$
\[
\boxed{
\vancy_{V,E,s}:=j_! \phi_{\sigma}[-1]\uCbb_{E^\vee}}\saf,
\]
a complex of sheaves on $\cV'$.

Several other objects of interest are determined by information derived from $s$.
The zero-scheme of $\sigma$ is a hypersurface, which we could call the {\em Cayley
hypersurface\/} of $s$. We will denote by $\cX'$ the closure of this hypersurface in $\cV'$
and by $\cX$ its trace in $\cV$; note that $\cO_\cV(\cX)=\cO_{E^\vee}(1)$. 
The singularity subscheme $\cY$ of $\cX$ has the following intrinsic description: 
by composition, \eqref{eq:diff} determines a distinguished morphism
\[
\sigma_\cY:\quad \cO(-1) \to \rho^* E^\vee|_X \to \rho^* T^\vee V|_X
\]
of bundles over $\cV_X=\Pbb(E^\vee|_X)$; then $\cY\subseteq \cV_X\subseteq \cV$
is the zero-scheme of $\sigma_\cY$. Similarly, $\cY'\subseteq \cV'_X \subseteq \cV'$ 
will denote the singularity subscheme of $\cX'$. 

It may be helpful to see local analytic descriptions of these objects. Let $x_1,\dots,x_n$
be local analytic coordinates at a point $v$ of $V$. For $e=\rk E$, the section $s$ may be 
described by an $e$-tuple $(f_1,\dots, f_e)$; so $X$ is defined by the ideal $(f_1,\dots,f_e)$
near $v$. Using fiber coordinates $(y_1,\dots, y_e, z)$
for $E^\vee\oplus \one$, $\cX$ (resp., $\cX'$) is defined by the degree-$1$ form
\[
y_1 f_1 + \cdots + y_e f_e
\]
in $\cV$ (resp., $\cV'$) and the ideal of the singularity subscheme $\cY$ (resp., $\cY'$) is
generated by the partial derivatives
\[
\left(
f_1,\dots, f_e, \left(\sum_{i=1}^e y_i  \frac{\partial f_i}{\partial x_j} \right)_{j=1,\dots,n}
\right)\saf.
\]
This also justifies the intrinsic description as a subscheme of $\cV_X$ (resp., $\cV'_X$) 
given above. As noted earlier, the intersections
$\cX=\cV\cap \cX'$, $\cY=\cV\cap \cY'$ are splayed.

The complex $\vancy_{V,E,s}:=j_! \phi_{\sigma}[-1]\uCbb_{E^\vee}$ is supported on 
$\cY'\subseteq \cV'_X$.

%%%

\section{Theorem~\ref{thm:mainII}}\label{sec:Chern}

Let $M$ be a nonsingular variety. The group of `conical Lagrangian cycles' on $M$ is the
free abelian group generated by cycles of conormal varieties $T^\vee_SM$ of closed 
(irreducible) subvarieties $S\subseteq M$, or equivalently their closures $\Tbb^\vee_SM$ in the 
projective completion $\Pbb(T^\vee M\oplus \one)$. 

Every constructible function $\alpha$ on $M$ determines a conical Lagrangian cycle
$\CC(\alpha)$. For this, recall that every constructible function can be written as a linear 
combination of local Euler obstructions. Following~\cite{MR2002g:14005} (which 
works in the cotangent bundle, rather than its completion), the characteristic cycle of the 
local Euler obstruction $\Eu_S$ of a subvariety $S$ of a nonsingular variety~$M$ is
\[
\CC(\Eu_S)=(-1)^{\dim S} [\Tbb^\vee_S M]\saf.
\]
From this description it is also clear that {\em every\/} conical Lagrangian cycle is
the characteristic cycle of a uniquely determined constructible function: up to signs, $\CC$
simply matches the basis for constructible functions consisting of local Euler obstructions 
with the basis for conical Lagrangian cycles consisting of conormal varieties.

One associates a characteristic cycle with an object $\cA^\bullet$ in the bounded derived category 
of constructible sheaves by means of its stalk Euler characteristic:
\[
\CC(\cA^\bullet):= \CC(\chi_\textrm{st}(\cA^\bullet))\saf.
\]
The {\em characteristic cycle of $S$\/} $\subseteq M$ is the characteristic cycle of the 
indicator function~$\one_S$:
\[
\CC(\one_S)=\CC(\uCbb_S) \in Z_{\dim M}(\Pbb(T^\vee M\oplus \one))\saf.
\]
Naturally, we will be especially interested in the characteristic cycle
\[
\CC(\vancy_{V,E,s})\saf,
\]
an element of $Z_{n+e}\Pbb(T^\vee \cV'\oplus \one)$, where $n=\dim V$ and $e=\rk E$.

We can associate Chern(-Schwartz-MacPherson) classes with conical Lagrangian cycles.
In fact, for any nonsingular variety $M$ and any cycle $C$ in $\Pbb(T^*M\oplus \one)$, we can 
define
\[
c_*(C):=(-1)^{\dim M} c(TM)\cap \pi_*(c(\cO(1))^{-1}\cap C)
\]
where $\pi:\Pbb(T^*M\oplus \one)\to M$ is the projection. 
This class is naturally defined in~$A_*(\pi(C))$.
With this definition, we have (see~\cite{MR2002g:14005}, with an apparent sign discrepancy
due to a different choice of projectivization)
\[
c_*([\Tbb^\vee_S M]) = (-1)^{\dim S} \cma(S)\in A_*S\saf,
\]
for every subvariety $S$ of $M$, where $\cma(S)$ stands for the {\em Chern-Mather\/} class 
of $S$. For instance, this class agrees with the total Chern class of the tangent bundle 
to $S$ if $S$ is itself nonsingular. 

The definition is extended to constructible functions and complexes 
of sheaves.
The {\em Chern-Schwartz-MacPherson\/} class of a subvariety $S$ is the Chern class of
its characteristic cycle:
\[
\csm(S)=c_*(\one_S) = c_*(\uCbb_S)\in A_*S\saf.
\]
In this sense, $c_*$ realizes MacPherson's natural transformation (\cite{MR0361141}).
In particular, and this is a key feature, $c_*$ commutes with proper push-forward.

We will need the following observation. Let $M$ be a nonsingular variety, 
$\alpha=\sum_S m_S \Eu_S $ a constructible
function on $M$, and say that a nonsingular divisor $D\subseteq M$ is `transversal' 
to~$\alpha$ if it is transversal to (strata of Whitney stratifications of) all subvarieties $S$ 
appearing in this expression. 
This is automatic if e.g., for all $S$, the intersection of $D$ with $S$ is splayed.
For $C=\CC(\alpha)$, we let $C^\circ:=\CC(\alpha\cdot \one_{M\smallsetminus D})$. 
Thus, $C^\circ$ is the conical Lagrangian cycle corresponding to setting to zero the restriction 
of $\alpha$ to $D$.

\begin{lemma}\label{lem:set0}
If $C=\CC(\alpha)$ and $D$ is transversal to $\alpha$, then
\[
c_*(C^\circ)=(1+D)^{-1}\cap c_*(C)
\]
in the Chow group of the support of $C$.
\end{lemma}

\begin{proof}
Let $i:D\hookrightarrow M$ denote the inclusion. Then $\alpha\cdot \one_{M\smallsetminus D} 
= \alpha - i_* i^* \alpha$, therefore as $c_*$ commutes with proper push-forward:
\[
c_*(C^\circ)= c_*(\alpha)-i_* c_*(i^*\alpha)\saf.
\]
In order to evaluate $i_*c_*(i^*\alpha)$, by linearity we may assume that $\alpha=\Eu_S$ and
that $D$ and~$S$ meet transversally. Then
\[
i_*c_*(i^*\alpha)\overset{(1)}=i_*c_*(\Eu_{D\cap S})=i_*\cma(D\cap S)\overset{(2)}
=D (1+D)^{-1}\cma(S)
=D (1+D)^{-1}c_*(\alpha)\saf.
\]
Here, equalities (1) and (2) follow from Lemma~1.1 and the comments following 
Lemma~1.2 in~\cite{MR1311826}. (The methods used in {\it loc.cit.\/} apply without
change to the algebraic category.) Therefore
\[
c_*(\alpha\cdot \one_{M\smallsetminus D}) =
c_*(\alpha) - D (1+D)^{-1}c_*(\alpha) = (1+D)^{-1} c_*(\alpha)=(1+D)^{-1}\cap c_*(C)\saf,
\]
as stated.
\end{proof}

\begin{remark}
Much more general statements are proved by J\"org Sch\"urmann in \cite{MR3706222},
see especially Corollary~2.7 in {\it loc.cit.} The precise condition for such identities is that the 
inclusion $D\hookrightarrow M$ should be {\em non-characteristic\/} with respect to the support
of $C$.
\qede\end{remark}

Next, we record a useful realization of the characteristic cycle of the complex of
vanishing cycles. Let $U$ be a nonsingular algebraic variety and let $F\not\equiv 0$ be a 
globally defined regular function on $U$. We denote by $J$ the singularity subscheme of
the hypersurface $Z$ of $U$ defined by $F$; in local analytic coordinates $x_1,\dots, x_n$, 
the ideal of $J$ is
\[
\left(F, \left.\frac{\partial F}{\partial x_j}\right|_{j=1,\dots, n}\right)\saf.
\]
More intrinsically, $F$ determines a section $\delta F$ of the bundle of principal parts 
$\cP^1\cO_U$, restricting to $dF$ on $Z$, and $J$ is the zero-scheme of $\delta F$. 
\[
\xymatrix{
0 \ar[r] & \Omega^1_U \ar[r] & \cP^1\cO_U \ar[r] & \cO_U \ar[r] & 0 \\
& & U \ar[ul] \ar[u]^{\delta F} \ar[ur]_F 
}
\]
The blow-up $B\ell_JU$ of $U$ along $J$ may be realized
as the closure of the image of the induced morphism $U \dashrightarrow \Pbb(\cP^1\cO_U)$.
The exceptional divisor $W_J$ of the blow-up $B\ell_J U$ is supported on 
$\Pbb(T^\vee U)|_Z$ and determines a cone in $T^\vee U|_Z$ with closure $\Wbb_J$;
so $W_J=\Wbb_J\cap \Pbb(T^\vee U)$. We consider the cycle $[\Wbb_J]$ in 
$Z_n(\Pbb(T^\vee U\oplus \one))|_Z$; it is a conical Lagrangian cycle, and in fact the following holds.

\begin{lemma}\label{lem:phiF}
$\CC(\phi_F[-1] \uCbb_U)=(-1)^{\dim U}[\Wbb_J]$.
\end{lemma}

\begin{proof}
This equality may be verified locally analytically, and then it follows from Theorem~2.3,
Corollary~2.4, and Remark~2.5 in \cite{MR2002g:14005}. (The sign difference is due to the
added shift.)
\end{proof}

We apply the previous two lemmas to the situation in which $M=\cV'$, $D=\cV$, 
$U=E^\vee=M\smallsetminus D$, $F=\sigma$, with notation as in~\S\ref{sec:vancycbun}. 
Note that $J=U\cap \cY'$; if $\beta: B\ell_{\cY'} \cV' \to \cV'$ denotes the blow-up, then
$B\ell_J U\to U$ is the restriction of $\beta$ to $\beta^{-1}(U)$ and $W_J$ is the intersection with
the exceptional divisor $W_{\cY'}$. As above, $W_{\cY'}$ determines a conical Lagrangian
cycle~$[\Wbb_{\cY'}]$ in $\Pbb(T^\vee \cV'\oplus \one)$, such that $W_{\cY'} = 
\Wbb_{\cY'}\cap \Pbb(T^\vee \cV')$. 

Recall that $\vancy_{V,E,s}:=j_! \phi_\sigma[-1] \uCbb_{E^\vee}$.

\begin{prop}\label{prop:intE}
$c_*(\vancy_{V,E,s})=(-1)^{\dim \cV'}c(\cO_{\cV'}(1))^{-1}
\cap c_*([\Wbb_{\cY'}])$. 
\end{prop}

\begin{proof}
By Lemma~\ref{lem:set0}, it suffices to show that
\begin{equation}\label{eq:jlow}
\CC(j_! \phi_\sigma[-1] \uCbb_{E^\vee}) = (-1)^{\dim \cV'}[\Wbb_{\cY'}]^\circ\saf:
\end{equation}
indeed, $D=\cV$ is the zero-scheme of a section of $\cO_{\cV'}(1)$, and $\cV$ is splayed
with the constructible function~$\mu'$ corresponding to $\Wbb_{\cY'}$, since $\mu'$ is locally
pulled back from a factor independent of the transverse coordinate $z$ whose vanishing 
defines $\cV$.
Equality~\eqref{eq:jlow} amounts to the statement that the constructible function corresponding
to the left-hand side equals $0$ along $D=\cV$ and $\mu'$ in the complement $U$. 
The first statement is clear since we are extending by $0$; the second is equivalent to
\[
\CC(\phi_\sigma[-1] \uCbb_{E^\vee}) =(-1)^{\dim \cV'} [\beta^{-1}(U)\cap \Wbb_{\cY'}]
=(-1)^{\dim \cV'}[\Wbb_J]\saf,
\]
which is Lemma~\ref{lem:phiF}.
\end{proof}

Now we can prove Theorem~\ref{thm:mainII}. To clarify the notation used in that statement,
for a class $a=\sum_{i\ge 0} a_i$ indexed by codimension in $\cV'$, and $\cL$ a line bundle 
on $\cV'$, we let
\[
a\otimes \cL := \sum_{i\ge 0} \frac{a_i}{c(\cL)^i}\quad, 
\quad a^\vee:= \sum_{i\ge 0} (-1)^i a_i\saf.
\]
This notation satisfies a convenient calculus, see~\cite[\S2]{MR96d:14004}, which we 
freely use below. 

By Proposition~\ref{prop:intE}, the main task consists of computing
\[
c_*([\Wbb_{\cY'}])=(-1)^{\dim \cV'} c(T\cV')\cap \pi'_*(c(\cO_\Pbb(1))^{-1}\cap [\Wbb_{\cY'}])\saf,
\]
where $\cO_\Pbb(1)$ is the tautological line bundle over $\Pbb(T^\vee\cV'\oplus\one)$
and $\pi':\Pbb(T^\vee\cV'\oplus\one)\to \cV'$ is the projection.
Equivalently, since $[W_{\cY'}]=c_1(\cO(1))\cap [\Wbb_{\cY'}]$,
\[
c_*([\Wbb_{\cY'}])=(-1)^{\dim \cV'} c(T\cV')\cap \left(-\pi_*(c(\cO_\Pbb(1))^{-1}\cap [W_{\cY'}])
\right)\saf,
\]
where $\pi$ is the projection $\Pbb(T^\vee \cV')\to \cV'$.

Chasing the definition shows that, after restriction to $W_{\cY'}$, 
$\cO_\Pbb(1)\cong \cO_{W_{\cY'}}(1)\otimes \pi^*\cO_{\cV'}(1)$
(see e.g., \cite{MR2002g:14005}, proof of Theorem~3.1). Therefore
\begin{align*}
c(\cO_\Pbb(1))^{-1}\cap [W_{\cY'}] &= [W_{\cY'}] \otimes (\cO_{W_{\cY'}}(1)
\otimes \pi^*\cO_{\cV'}(1))
=\frac{[W_{\cY'}]}{1-W_{\cY'}}\otimes \pi^*\cO_{\cV'}(1)\\
&=-\left(\frac{[W_{\cY'}]}{1+W_{\cY'}}\right)^\vee\otimes \pi^*\cO_{\cV'}(1)\saf.
\end{align*}
As $\pi\equiv \beta$ after restriction to $\cY'$,
\[
-\pi_*\left(c(\cO_\Pbb(1))^{-1}\cap [W_{\cY'}]\right)=s(\cY',\cV')^\vee\otimes \cO_{\cV'}(1)\saf,
\]
since $\beta: B\ell_{\cY'}\cV'\to \cV'$ is birational and $W_{\cY'}=\beta^{-1}(\cY')$. 
(Use~\cite[Proposition~4.2(a)]{85k:14004}
and the projection formula.)
Next, $\cV'=\Pbb(E^\vee\oplus\one)$ maps to $V$ by $p'$. By the Euler sequence
\[
\xymatrix{
0 \ar[r] & \cO_{\cV'} \ar[r] & ({p'}^*E^\vee \oplus \cO_{\cV'}) \otimes \cO_{\cV'}(1) \ar[r] &
T_{\cV' / V} \ar[r] & 0
}
\]
we have
\[
c(T\cV')=c({p'}^*TV) c(T_{\cV' / V}) = c({p'}^*TV) c({p'}^*E^\vee \otimes \cO_{\cV'}(1)) 
c(\cO_{\cV'}(1)) \saf.
\]
Putting all together,
\[
c_*(\CC(\vancy_{V,E,s}))=
c({p'}^*TV)c({p'}^*E^\vee\otimes\cO_{\cV'}(1))\cap
\left(s(\cY',\cV')^\vee \otimes \cO_{\cV'}(1)\right)
\]
and this is the statement of Theorem~\ref{thm:mainII}.
(The bundles in this formula may be restricted to $X$, since $\cY'\subseteq \cV'_X=p'^{-1}(X)$.)
\qed 

%%%

\section{Theorem~\ref{thm:mainCC}}\label{sec:mainpf}

Recall that we are considering the zero-scheme $X=Z(s)$ of a nonzero section $s$ of
a vector bundle $E$ of rank $e$ over a nonsingular variety $V$ of dimension $n$.
We introduced the complex of sheaves $\vancy_{V,E,s}:=j_! \phi_\sigma [-1] \uCbb_{E^\vee}$
on $\cV'=\Pbb(E^\vee\oplus \one)$; $j$ is the embedding $E^\vee \hookrightarrow \cV'$
and $\sigma$ is the Cayley form on $E^\vee$ determined by $s$: $\sigma(v):=v(s)$. 
The complex is in fact supported on $\cY'$, a subscheme of the restriction $\cV'_X$ of 
$\cV'$ to $X$. We denote by $p'$ the projection $\cV'\to V$.
We collect some notation in the following diagram.
\[
\xymatrix{
\cY' \ar@{^(->}[r] & \cV'_X \ar[d]_{\rho'} \ar@{^(->}[r] & \cV' \ar[d]^{p'} & E^\vee \ar@{_(->}[l]_j \ar[dl] \\
& X \ar@{^(->}[r]^\iota & V
}
\]
Our objective in this section is the proof of the following result;
all direct images in this paper are implicitly {\em derived\/} direct images.

\begin{prop}\label{prop:dirpf}
$p'_* \vancy_{V,E,s} \cong \iota_*\uCbb_X[-2e]$.
\end{prop}

\begin{remark}
This result may be viewed as an instance of {\em dimensional reduction;\/} see, 
e.g.,~\cite[\S2.4]{MR4379049} and references therein.
\qede\end{remark}

Proposition~\ref{prop:dirpf} implies the equality of characteristic cycles
\[
p'_*\CC(\vancy_{V,E,s})=\CC(\one_X)
\]
where on the left $p'_*$ denotes the (Lagrangian) push-forward mapping conical
Lagrangian cycles in the cotangent bundle of $\cV'$ to conical Lagrangian cycles in the
cotangent bundle over $V$. This is Theorem~\ref{thm:mainCC}.

The rest of this section is devoted to the proof of Proposition~\ref{prop:dirpf}.

For this purpose we introduce an auxiliary pencil $\Gamma\subseteq \cV'\times \Abb^1$.
The projective bundle $\cV'=\Pbb(E^\vee\oplus\one)$ carries a tautological line bundle $\cO(1)$,
with two distinguished sections: the section $z$ defining the hyperplane bundle 
$\cV:=\Pbb(E^\vee\oplus 0)\cong \Pbb(E^\vee)$, and the section $\sigma_{\cX'}$ defining
the Cayley hypersurface $\cX'$, i.e., extending $\sigma$ from $E^\vee$. 
As noted at the end of~\S\ref{sec:vancycbun}, $\cX'$ and $\cV$ are splayed in $\cV'$.
We define $\Gamma$ by the vanishing of $\sigma_{\cX'}-tz$:
\[
\Gamma=Z(\sigma_{\cX'}-tz) \subseteq \cV'\times \Abb^1
\]
where $t$ is the coordinate in the $\Abb^1$-factor, i.e., the projection $\cV'\times \Abb^1
\to \Abb^1$. 

The restriction of $t$ defines a globally defined function $\tau: \Gamma \to \Cbb$.
Note that
\begin{itemize}
\item[(i)]
The projection to $\cV'$ induces an isomorphism $\Gamma\cap \{z\ne 0\} \overset\sim\to E^\vee$, 
and $\sigma\equiv\tau$ under this isomorphism; and
\item[(ii)]
$\tau^{-1}(0)\cong \cX'$.
\end{itemize}

\begin{lemma}\label{lem:idcom}
As complexes on $\tau^{-1}(0) \cong \cX'$,
\[
\phi_\tau \uCbb_\Gamma \cong j_! \phi_\sigma \uCbb_{E^\vee}\saf.
\]
\end{lemma}

\begin{proof}
The restrictions of the complexes agree on $\Gamma\cap \{z\ne 0\}\cong E^\vee$, by (i);
so it suffices to verify that $\phi_\tau \uCbb_\Gamma$ vanishes along the base locus
$\sigma_{\cX'}=z=0$, i.e., along $\cX=\cX'\cap \cV$. 

This is a general fact about base loci of pencils under genericity assumptions: 
see~\cite[Proposition~4.1]{MR3053711}, or~\cite[Proposition~5.1]{MR2002g:14005} for
the key computation.
In the situation we are considering, the intersection of $\cX'$ and $\cV$ is splayed, and
this leads to a simplification of the argument; we sketch it here for the convenience of 
the reader. 

It suffices to verify that the Milnor fiber $T_\delta$ of $\tau$ at every point $x$ of 
$\cX=\cX'\cap\cV$ is contractible. Analytically near $x$, $\cX'$ is given by the vanishing 
of a function $F(y)$ with $y\in \cV$, and $\cV$ is given by $z=0$. 
The pencil $\Gamma$ has equation $F(y)=tz$ in $\cV'\times \Abb^1$, and $x$ has
coordinates $(a,z,t)$ with $a\in \cV$, $F(a)=0$, and $z=t=0$. Use the intersection of
$\Gamma$ with a polydisc neighborhood of $x$:
\[
N_{\epsilon, \eta, \lambda}:=\Gamma\cap 
\{(y,z,t)\,|\, |y-a|<\epsilon,\, |z|<\eta,\, |t|<\lambda\}\saf,
\]
with $0<\epsilon, \eta, \lambda \ll 1$.
Up to homotopy, the Milnor fiber is 
$T_\delta:=N_{\epsilon, \eta, \lambda}\cap \tau^{-1}(\delta)$, with $\delta>0$
small compared to $\epsilon, \eta,\lambda$. Thus, $T_\delta$ consists of
$(y,z,\delta)\in \cV'\times \Abb^1$ with 
\[
 |y-a|<\epsilon,\quad |z|<\eta,\quad F(y)=\delta z\saf.
\]
Since $\delta\ne 0$, $z=\frac {F(y)}\delta$ is determined by $y$, so we have a diffeomorphism
\[
T_\delta\cong \{y\in \cV\,|\, |y-a|<\epsilon, \, |F(y)| < |\delta| \eta\}\saf. 
\]
This is the (filled) Milnor tube, which deformation-retracts to the central fiber in this
$\epsilon$-neighborhood of $a$ in $\cV$.
The central fiber is contractible, by the local conical structure theorem 
(\cite[Theorem~2.10]{MR239612}), and this concludes the verification.
\end{proof}

By Lemma~\ref{lem:idcom}, Proposition~\ref{prop:dirpf} is reduced to the statement
\begin{equation}\label{eq:redu}
\gamma_* \phi_\tau[-1] \uCbb_\Gamma \cong \iota_*\uCbb_{X\times\{0\}}[-2e]
\end{equation}
where $\gamma: \Gamma \subseteq \cV'\times \Abb^1 \to V\times \Abb^1$ is the restriction
of $p'\times \id$ and $\iota$ now denotes the inclusion $X\cong X\times \{0\}\hookrightarrow 
V\times \{0\}\hookrightarrow V\times \Abb^1$.

The morphism $\gamma: \Gamma \to V\times \Abb^1$ is a $\Pbb^{e-1}$-bundle over the
complement of $X\times \{0\}$, and a $\Pbb^e$-bundle (in fact, $\cV'_X$) over $X\times \{0\}$.
It follows that $\gamma_* \uCbb_\Gamma$ restricts on the 
complement to a direct
sum $\oplus_{k=0}^{e-1} \uCbb [-2k]$ of shifts of the constant sheaf. 
Powers of the pull-back of the hyperplane class $c_1(\cO(1))$ from $\cV'$ determine
a global morphism $\oplus_{k=0}^{e-1} \uCbb_{V\times\Abb^1}[-2k] \to
\gamma_*\uCbb_\Gamma$ restricting to an isomorphism over the complement;
the $e$-th power provides the additional factor for the top cohomology 
of the $\Pbb^e$-bundle over $X\times \{0\}$. Thus, there is a distinguished triangle
\[
\oplus_{k=0}^{e-1} \uCbb_{V\times\Abb^1}[-2k]
\longrightarrow
\gamma_*\uCbb_\Gamma
\longrightarrow
\iota_* \uCbb_{X\times\{0\}}[-2e]
\xrightarrow{+1}\saf.
\]
The constant terms on the left are annihilated by $\phi_t[-1]$, since $V\times \Abb^1$
is a product. Therefore
\[
\phi_t[-1] \gamma_* \uCbb_\Gamma \cong \phi_t[-1] \iota_* \uCbb_{X\times\{0\}}[-2e]\saf.
\]
The vanishing cycles functor commutes with (proper derived) push-forward. We then have
\[
\phi_t[-1] \gamma_* \uCbb_\Gamma \cong \gamma_* \phi_\tau [-1]\uCbb_\Gamma
\]
while
\[
\phi_t[-1] \iota_* \uCbb_{X\times\{0\}}[-2e] \cong \iota_* \phi_0[-1] \uCbb_{X\times\{0\}}[-2e]
=\iota_* \uCbb_{X\times\{0\}}[-2e]\saf.
\]
This concludes the proof of~\eqref{eq:redu}, and hence of Proposition~\ref{prop:dirpf}
and Theorem~\ref{thm:mainCC}.

%%%

\section{The Chern-Schwartz-MacPherson class of an embedded scheme}\label{sec:CSM}

Once again, $\iota: X\hookrightarrow V$ denotes a closed subscheme of an $n$-dimensional
nonsingular variety 
$V$, obtained as the zero-scheme of a section $s$ of a rank-$e$ vector bundle $E$ over $V$.
We let $\cV=\Pbb(E^\vee)$, $\cV'=\Pbb(E^\vee\oplus \one)$, and in~\S\ref{sec:vancycbun}
we have defined distinguished subschemes $\cY\subseteq \cV$, $\cY'\subseteq \cV'$, 
locally detecting linear dependences among the differentials of the components of the section $s$.

The main result Theorem~2.5 of~\cite{MR4010562} is the following formula for the
Chern-Schwartz-MacPherson class of $X$. 
{\small
\begin{equation}\label{eq:mainfor}
\iota_* \csm(X) =
\frac{c(TV)}{c(E)}\ctop(E)\cap [V] +
c(TV)\cap p_* \left(
\frac{c(p^* E^\vee\otimes \cO(1))}{c(\cO(1))} \cap
\left(s(\cY,\cV)^\vee\otimes_{\cV} \cO(1)\right)
\right)
\end{equation}}%
where $p:\cV\to V$ is the projection. The first summand in the r.h.s.~vanishes if, for example,
the rank of $E$ exceeds the dimension of $V$.

Note that this statement is an equality in the Chow group {\em of the ambient variety $V$.\/}
The results obtained in~\S\S\ref{sec:Chern}-\ref{sec:mainpf} imply an analogous formula
{\em in the Chow group of $X$,\/} and without the extra term on the r.h.s.
Recall that $\rho':\cV'_X\to X$ denotes the restriction of $p':\cV'\to V$. 

\begin{theorem}\label{thm:CSM}
\begin{equation}\label{eq:upg}
\boxed{
\csm(X) = c(TV|_X) \cap \rho'_*\left(c({\rho'}^*E^\vee|_X\otimes\cO(1))\cap
(s(\cY',\cV')^\vee \otimes_{\cV'} \cO(1))\right)
}
\end{equation}
in $A_*X$.
\end{theorem}

\begin{proof}
By Proposition~\ref{prop:dirpf} and the covariance property of $c_*$,
\[
\csm(X)=c_*(\uCbb_X)=c_*(\rho'_*(\Kbb^\bullet_{V,E,s}))=\rho'_* (c_*(\Kbb^\bullet_{V,E,s}))\saf.
\]
Then~\eqref{eq:upg} follows from the explicit computation of the Chern class of the 
characteristic cycle of $\vancy_{V,E,s}$ obtained in Theorem~\ref{thm:mainII}.
\end{proof}

We view Theorem~\ref{thm:CSM} as the primary intersection-theoretic result of this paper.
Identity~\eqref{eq:upg} relates directly the Chern-Schwartz-MacPherson class 
of an arbitrary embeddable subscheme to standard operations in intersection theory, and
in particular to the {\em Segre class\/} of a naturally defined subscheme of a projective
bundle over the ambient variety~$V$. Algorithms exist for the computation of Segre
classes and, as noted in the introduction, there is substantial current interest in the study
of {\em Segre-}Schwartz-MacPherson classes, for which~\eqref{eq:upg} provides a
very explicit formula.

Concerning the shape of~\eqref{eq:upg} vis-a-vis~\eqref{eq:mainfor}, we note that replacing
$E$ by $E\oplus \one$ in~\eqref{eq:mainfor} also annihilates the top Chern class, and it is
easy to see that the remaining term agrees with the r.h.s.~of~\eqref{eq:upg} after push-forward
to $A_*V$. Conversely, it is natural to ask whether~\eqref{eq:mainfor} fully follows 
from~Theorem~\ref{thm:CSM}. This is indeed the case, as a consequence of an
expression for Fulton's 
{\em localized Chern class\/} in terms of the same general ingredients appearing 
in~\eqref{eq:upg}. Recall that the choice of the section $s$ of the vector bundle $E$ 
over $V$, with $X=Z(s) \overset\iota\hookrightarrow V$, determines a class, denoted 
$\Zbb(s)$ in~\cite[\S14.1]{85k:14004}, such that $\Zbb(s)\in A_{n-e}X$ and 
$\iota_*\Zbb(s)=\ctop(E)\cap [V]$. By definition, $\Zbb(s)=o^! [V]$ is the refined
intersection product of $V\overset s\to E$ by the zero-section $o$, in the fiber square
\[
\xymatrix{
X \ar[r] \ar[d]_\iota & V \ar[d]^s \\
V \ar[r]^o & E
}\saf.
\]
\begin{prop}\label{prop:diffy}
\begin{equation}\label{eq:diffy}
\Zbb(s)=c(E|_X)\cap \rho'_* \left(
\frac{c({\rho'}^* E|_X^\vee\otimes \cO(1))} {c(\cO(1))}\cap
\left(s(\cY',\cV')^\vee\otimes_{\cV'} \cO(1)\right)
\right)\saf.
\end{equation}
\end{prop}

This expression is particularly intriguing since $\Zbb(s)$ is a class of pure dimension
$\dim V-\rk E$, and it is not clear {\em a priori} that the r.h.s.~only has a nonzero
component in a single dimension. Also note the similarity of this expression (which
is computed in the `stabilized' $\cV'_X=\Pbb(E^\vee|_X\oplus \one)$) with the 
last term in the r.h.s.~of~\eqref{eq:mainfor} (which is computed in the `unstabilized' 
$\cV_X=\Pbb(E^\vee|_X)$).

\begin{proof}
The proof of this statement is somewhat technical, and we limit ourselves to a sketch.
Recall that $\cY'$ is locally defined by the ideal
\[
\left(
f_1,\dots, f_e, \left(\sum_{i=1}^e y_i  \frac{\partial f_i}{\partial x_j} \right)_{j=1,\dots,n}
\right)
\]
in $\cV'$; this ideal contains the ideal $(f_1,\dots, f_e)$ of $\cV'_X$ in $\cV'$.
One can verify that the Segre class $s(\cY',\cV')$ in the r.h.s.~of~\eqref{eq:diffy}
may be replaced by $s(\cV'_X,\cV')={\rho'}^*s(X,V)$ without affecting the result.
Then a formal computation using properties of the ${}^\vee$, $\otimes_{\cV'}$
notation proves that
\[
\rho'_* \left(
\frac{c({\rho'}^* E|_X^\vee\otimes \cO(1))} {c(\cO(1))}\cap
\left({\rho'}^* s(X,V)^\vee\otimes_{\cV'} \cO(1)\right)
\right)=c(E|_X)^{-1}\{c(E|_X)\cap s(X,V)\}_{n-e}\saf,
\]
and the result follows. 
\end{proof}

Next, since the intersection $\cY=\cV\cap \cY'$ is splayed, and viewing $\cV$ as a 
divisor in $\cV'$,
\[
s(\cY,\cV) = \cV \cdot s(\cY',\cV') 
\]
(this follows from e.g., \cite[Lemma~4.1]{MR3415650}). This fact and simple manipulations,
using that $\cO_{\cV'}(\cV)=\cO(1)$, show that
\begin{multline*}
\rho'_*\left(c({\rho'}^*E^\vee|_X\otimes\cO(1))\cap
(s(\cY',\cV')^\vee \otimes_{\cV'} \cO(1))\right) \\
-
\rho_* \left(
\frac{c(\rho^* E^\vee|_X\otimes \cO(1))}{c(\cO(1))} \cap
\left(s(\cY,\cV)^\vee\otimes_{\cV} \cO(1)\right)
\right) \\
=
\rho'_* \left(
\frac{c({\rho'}^* E^\vee|_X\otimes \cO(1))}{c(\cO(1))} \cap
\left(s(\cY',\cV')^\vee\otimes_{\cV'} \cO(1)\right)
\right)
\end{multline*}
and this equals $c(E|_X)^{-1}\cap \Zbb(s)$ by Proposition~\ref{prop:diffy}.

The following statement records the result of this computation, and completes the proof
that the main result of~\cite{MR4010562} holds in the Chow group of~$X$.

\begin{corol}\label{cor:milnor}
\[
\csm(X)-\frac{c(TV|_X)}{c(E|_X)} \cap \Zbb(s)
=
c(TV|_X)\cap \rho_* \left(
\frac{c(\rho^* E|_X^\vee\otimes \cO(1))}{c(\cO(1))} \cap
\left(s(\cY,\cV)^\vee\otimes_{\cV} \cO(1)\right)
\right)
\]
in $A_*X$.
\end{corol}

The second term on the l.h.s.~vanishes if, for example, the rank of $E$ exceeds the 
dimension of $V$.
It is of course interesting to consider cases in which the term does {\em not\/} vanish.

\begin{example}\label{exa:complint}
If $s$ is a {\em regular\/} section of $E$, then $X$ is a local complete intersection with normal
bundle $E|_X$, $\Zbb(s)=[X]$ (by~\cite[Proposition~14.1(c)]{85k:14004}), hence
$\frac{c(TV|_X)}{c(E|_X)} \cap \Zbb(s)$ equals the Chern class of the virtual tangent bundle
of $X$. In this case the expression in Corollary~\ref{cor:milnor} computes the
{\em Milnor class\/} of $X$, up to a sign. The expression holds in the Chow group of $X$,
and requires no assumption of positivity on $E$ or the existence of auxiliary general sections.
\qede\end{example}

%%%

%%%


\begin{thebibliography}{CBCMS26}

\bibitem[AF15]{MR3415650}
Paolo Aluffi and Eleonore Faber.
\newblock Chern classes of splayed intersections.
\newblock {\em Canad. J. Math.}, 67(6):1201--1218, 2015.

\bibitem[Alu94]{MR96d:14004}
Paolo Aluffi.
\newblock Mac{P}herson's and {F}ulton's {C}hern classes of hypersurfaces.
\newblock {\em Internat. Math. Res. Notices}, (11):455--465, 1994.

\bibitem[Alu99]{MR2001i:14009}
Paolo Aluffi.
\newblock Chern classes for singular hypersurfaces.
\newblock {\em Trans. Amer. Math. Soc.}, 351(10):3989--4026, 1999.

\bibitem[Alu03]{MR1956868}
Paolo Aluffi.
\newblock Computing characteristic classes of projective schemes.
\newblock {\em J. Symbolic Comput.}, 35(1):3--19, 2003.

\bibitem[Alu19]{MR4010562}
Paolo Aluffi.
\newblock The {C}hern-{S}chwartz-{M}ac{P}herson class of an embeddable scheme.
\newblock {\em Forum Math. Sigma}, 7:Paper No. e30, 28, 2019.

\bibitem[CBCMS26]{CCMS}
R.~Callejas-Bedregal, F.~Caraballo, M.~F.~Z. Morgado, and J.~Seade.
\newblock The {C}ayley-{B}edregal reduction for {M}ilnor and
  {H}irzebruch-{M}ilnor classes.
\newblock arXiv:2611.13267, 2026.

\bibitem[CBMS14]{MR3232012}
R.~Callejas-Bedregal, M.~F.~Z. Morgado, and J.~Seade.
\newblock L\^{e} cycles and {M}ilnor classes.
\newblock {\em Invent. Math.}, 197(2):453--482; Erratum, 483--489, 2014.

\bibitem[Ful84]{85k:14004}
William Fulton.
\newblock {\em Intersection theory}.
\newblock Springer-Verlag, Berlin, 1984.

\bibitem[GKZ94]{MR1264417}
I.~M. Gel'fand, M.~M. Kapranov, and A.~V. Zelevinsky.
\newblock {\em Discriminants, resultants, and multidimensional determinants}.
\newblock Mathematics: Theory \& Applications. Birkh\"{a}user Boston, Inc.,
  Boston, MA, 1994.

\bibitem[Hel17]{MR3608162}
Martin Helmer.
\newblock Computing characteristic classes of subschemes of smooth toric
  varieties.
\newblock {\em J. Algebra}, 476:548--582, 2017.

\bibitem[HH20]{MR4011552}
Corey Harris and Martin Helmer.
\newblock Segre class computation and practical applications.
\newblock {\em Math. Comp.}, 89(321):465--491, 2020.

\bibitem[Jos15]{MR3484270}
Christine Jost.
\newblock Computing characteristic classes and the topological {E}uler
  characteristic of complex projective schemes.
\newblock {\em J. Softw. Algebra Geom.}, 7:31--39, 2015.

\bibitem[Kin22]{MR4379049}
Tasuki Kinjo.
\newblock Dimensional reduction in cohomological {D}onaldson-{T}homas theory.
\newblock {\em Compos. Math.}, 158(1):123--167, 2022.

\bibitem[KZJ25]{MR4969301}
Allen Knutson and Paul Zinn-Justin.
\newblock Generic pipe dreams, lower-upper varieties, and
  {S}chwartz-{M}ac{P}herson classes.
\newblock {\em S\'{e}m. Lothar. Combin.}, 93B:Art. 27, 12, 2025.

\bibitem[Mac74]{MR0361141}
R.~D. MacPherson.
\newblock Chern classes for singular algebraic varieties.
\newblock {\em Ann. of Math. (2)}, 100:423--432, 1974.

\bibitem[Max20]{MR4190086}
Lauren\c{t}iu~G. Maxim.
\newblock Notes on vanishing cycles and applications.
\newblock {\em J. Aust. Math. Soc.}, 109(3):371--415, 2020.

\bibitem[Mil68]{MR239612}
John Milnor.
\newblock {\em Singular points of complex hypersurfaces}.
\newblock Annals of Mathematics Studies, No. 61. Princeton University Press,
  Princeton, NJ; University of Tokyo Press, Tokyo, 1968.

\bibitem[MNS25]{MR4925160}
Leonardo~C. Mihalcea, Hiroshi Naruse, and Changjian Su.
\newblock Hook formulae from {S}egre-{M}ac{P}herson classes.
\newblock {\em Algebr. Comb.}, 8(3):655--685, 2025.

\bibitem[MSS13]{MR3053711}
Laurentiu Maxim, Morihiko Saito, and J\"org Sch\"urmann.
\newblock Hirzebruch-{M}ilnor classes of complete intersections.
\newblock {\em Adv. Math.}, 241:220--245, 2013.

\bibitem[Ohm16]{MR3585782}
Toru Ohmoto.
\newblock Singularities of maps and characteristic classes.
\newblock In {\em School on real and complex singularities in {S}\~{a}o
  {C}arlos, 2012}, volume~68 of {\em Adv. Stud. Pure Math.}, pages 191--265.
  Math. Soc. Japan, [Tokyo], 2016.

\bibitem[PP95]{MR1311826}
Adam Parusi{\'n}ski and Piotr Pragacz.
\newblock Chern-{S}chwartz-{M}ac{P}herson classes and the {E}uler
  characteristic of degeneracy loci and special divisors.
\newblock {\em J. Amer. Math. Soc.}, 8(4):793--817, 1995.

\bibitem[PP01]{MR2002g:14005}
Adam Parusi{\'n}ski and Piotr Pragacz.
\newblock Characteristic classes of hypersurfaces and characteristic cycles.
\newblock {\em J. Algebraic Geom.}, 10(1):63--79, 2001.

\bibitem[PR22]{MR4381917}
Sutipoj Promtapan and Rich\'{a}rd Rim\'{a}nyi.
\newblock Characteristic classes of symmetric and skew-symmetric degeneracy
  loci.
\newblock In {\em Facets of algebraic geometry. {V}ol. {II}}, volume 473 of
  {\em London Math. Soc. Lecture Note Ser.}, pages 254--283. Cambridge Univ.
  Press, Cambridge, 2022.

\bibitem[Sch12]{MR3074936}
J\"{o}rg Sch\"{u}rmann.
\newblock Nearby cycles and characteristic classes of singular spaces.
\newblock In {\em Singularities in geometry and topology}, volume~20 of {\em
  IRMA Lect. Math. Theor. Phys.}, pages 181--205. Eur. Math. Soc., Z\"{u}rich,
  2012.

\bibitem[Sch17]{MR3706222}
J\"org Sch\"urmann.
\newblock Chern classes and transversality for singular spaces.
\newblock In {\em Singularities in geometry, topology, foliations and
  dynamics}, Trends Math., pages 207--231. Birkh\"auser/Springer, Cham, 2017.

\bibitem[Ver81]{MR629126}
J.-L. Verdier.
\newblock Sp\'ecialisation des classes de {C}hern.
\newblock In {\em The {E}uler-{P}oincar\'e characteristic ({F}rench)},
  volume~82 of {\em Ast\'erisque}, pages 149--159. Soc. Math. France, Paris,
  1981.

\end{thebibliography}
\end{document}